\documentclass[aps,pre,reprint,superscriptaddress,amsmath,amssymb,floatfix]{revtex4-2}

\usepackage{dcolumn}
\usepackage{bm}
\usepackage{graphicx}
\usepackage[dvipsnames]{xcolor}
\usepackage{amsmath,amsthm,amssymb}
\usepackage{verbatim} 
\usepackage{hyperref}

\usepackage[figcolor=white]{todonotes}

\newcommand{\dd}{\mathrm{d}}
\newcommand{\e}{\mathrm{e}}

\newcommand{\R}{\mathbb{R}} 

\newcommand{\Lap}{\mathcal{L}}

\begin{document}

\title{Discrete Transparent Boundary Conditions for the Fokker-Planck Equation}

\author{Jasur Matrasulov}
\affiliation{
EMU University, Bunyodkor Ave. 42a, Tashkent 100100, Uzbekistan
}

\author{Karimjon Sabirov}
\affiliation{
Tashkent State University of Economics,
49 Islam Karimov street,
100066, Tashkent, Uzbekistan
}

\author{Jambul Yusupov}
\affiliation{
Kimyo International University in Tashkent,
Shota Rustaveli Str.~156,
Tashkent 100121, Uzbekistan
}

\author{Matthias Ehrhardt}
\affiliation{
Applied and Computational Mathematics,
University of Wuppertal,
Gau{\ss}strasse~20,
42119 Wuppertal, Germany
}

\begin{abstract}
Many problems governed by the Fokker-Planck equation are posed on unbounded domains, while numerical simulations require a bounded computational domain.
We address this mismatch by constructing transparent boundary conditions for the Fokker-Planck equation on the real line, which allow the whole-line problem to be solved on a finite interval without spurious effects of the artificial boundaries.
For a harmonic confining potential we derive exact transparent boundary conditions in closed form and discuss approximate, simpler conditions obtained by operator factorization.
We further develop discrete transparent boundary conditions that are
derived for the positivity-preserving Chang-Cooper scheme, apply to general confining potentials, and retain the conservation and positivity properties of the underlying discretization.
Numerical experiments demonstrate the accuracy of the proposed conditions and their advantages over reflecting and approximate boundary conditions.
\end{abstract}

\maketitle

\section{Introduction}\label{sec:intro}
The Fokker-Planck equation (FPE) is a fundamental evolution equation for the \emph{probability density function (PDF)} associated with stochastic processes.
It describes how the PDF changes over time and has found broad applications in physics, chemistry, biology, aerospace engineering, climate science, and the study of complex systems \cite{Risken1989, Pavliotis2014, Bogachev2015}.
Controlling stochastic transport and evolution is important for developing tunable models of materials and physical devices \cite{Annunziato2013, Annunziato2013b, Yusupov2026}.
Various aspects of the FPE 
are discussed in Refs.~\cite{Cordier2005, Jensen2008, Xu2020, Nakamura2020, MatrasulovSabirov2022}.

Many FPE problems are naturally posed on the whole real line, whereas numerical methods work on a bounded interval.
The usual remedies, a very large interval or a reflecting (zero-flux) wall, either waste computational effort or change the solution, because probability that leaves the interval can return under the action of a confining drift.
\emph{Transparent boundary conditions (TBCs)} resolve this dilemma: they are boundary conditions on a finite computational interval whose solution coincides with the restriction of the whole-line solution
\cite{Antoine2008, Ehrhardt2001, Ehrhardt1997, Zisowsky2006, Arnold2003, Arnold2012, Ruprecht2008, WuZhang2011, Feshchenko2013, Antoine2014, Petrov2016, HanHuang2002b, HanHuang2002a, WuSun2004, Zheng2007, DitkowskiSuhov2008, SuhovDitkowski2011, Chouly2022}.
They are well developed for Schr\"odinger, heat and convection-diffusion equations \cite{Antoine2008, Ehrhardt2001, Zisowsky2006, HanHuang2002a, HanHuang2002b, WuSun2004}, but much less so for drift-diffusion problems with an unbounded, confining drift such as the FPE of the \emph{Ornstein-Uhlenbeck (OU)} process.
In this case the exterior problem has variable coefficients and the classical constant-coefficient construction does not apply directly.

In this work we derive TBCs for the FPE on the real line and make the following contributions.
(i) For the OU process we derive the \emph{exact Dirichlet-to-Neumann (DtN)} maps in the Laplace domain in closed form in terms of parabolic cylinder functions (Sec.~\ref{sec:exactTBC}).
(ii) We show that the formal factorization approach yields only approximate \emph{absorbing boundary conditions (ABCs)}, identify them as the large-$|s|$ asymptotics of the exact maps, and give first- and second-order conditions in the time domain (Sec.~\ref{sec:ABC}).
(iii) We discretize the FPE with the state-of-the-art, positivity-preserving \emph{Chang-Cooper scheme} \cite{ChangCooper1970, Larsen1985, Mohammadi2015} and derive a \emph{discrete} TBC from the $\mathcal{Z}$-transform of the fully discrete exterior problem (Sec.~\ref{sec:DTBC}), in the spirit of Refs.~\cite{Ehrhardt2001, Zisowsky2006, Arnold2003}.
It applies to general confining drifts and reproduces the whole-line discrete solution up to round-off.
(iv) We compare all conditions in numerical experiments against exact solutions and a large-domain reference (Sec.~\ref{sec:results}).

\section{The Fokker-Planck equation on the real line}\label{sec:FP}
We consider the FPE with potential $V$, friction $\gamma>0$ and constant diffusion coefficient $D>0$,
\begin{equation}\label{fpe0}
   \frac{\partial f}{\partial t}
   =  D\frac{\partial^2 f}{\partial x^2}+ \gamma\frac{\partial}{\partial x}\bigl(V'(x)f\bigr),\quad x\in\R,\; t>0,
\end{equation}
with initial data $f(x,0)=f_I(x)\ge0$, $\int_\R f_I\,\dd x=1$.
Equation \eqref{fpe0} is in 
the form $\partial_t f = \partial_x J$, with the flux
\begin{equation}\label{eq:flux}
    J(x,t) = D\,\partial_x f+\gamma V'(x) f .
\end{equation}
Note that $J$ is the negative of the usual \emph{probability current}.
With this sign convention the \emph{mass} in a finite  interval $(a,b)$ changes according to the balance law
\begin{equation}\label{eq:massbalance}
   \frac{\dd}{\dd t}\int_a^b f(x,t)\,\dd x
   = J(b,t)-J(a,t).
\end{equation}
In particular, the \emph{total probability} is conserved on the real line $\R$: $\frac{\dd}{\dd t}\int_\R f\,\dd x=0$, and $f$ remains nonnegative.
Both properties should be respected by a structure-preserving (i.e.\ mimetic) numerical scheme.

Our main example is the diffusive harmonic oscillator (OU process), with the potential $V(x)=x^2/2$ \cite{Risken1989},
\begin{equation}\label{eq:fpe1}
\frac{\partial f}{\partial t}
= D\,\frac{\partial^2 f}{\partial x^2}
  +\gamma\frac{\partial}{\partial x}(xf)
= D \,\frac{\partial^2 f}{\partial x^2}
+\gamma f+\gamma x \,\frac{\partial f}{\partial x}.
\end{equation}
For the initial condition $f(x,0)=\delta(x-x_0)$, the solution of Eq.~\eqref{eq:fpe1} reads, cf.\  \cite{Risken1989}
\begin{equation}\label{eq:green}
f(x,t)
=\sqrt{\frac{\gamma}{2\pi D(1-\e^{-2\gamma t})}}
\exp\Biggl[-\frac{\gamma(x-\e^{-\gamma t}x_0)^2}{2D(1-\e^{-2\gamma t})}\Biggr].
\end{equation}
More generally, since Eq.~\eqref{eq:fpe1} is linear, convolving Eq.~\eqref{eq:green} with a Gaussian initial density with mean $x_0$ and variance $s_0^2$ shows that the solution stays Gaussian, i.e.
\begin{equation}\label{eq:gauss}
\begin{gathered}
f(x,t) = \frac{1}{\sqrt{2\pi v(t)}}\exp\Bigl[-\frac{(x-m(t))^2}{2v(t)}\Bigr],\\
m(t)=x_0\,\e^{-\gamma t},\qquad
v(t)=s_0^2\,\e^{-2\gamma t}+\frac{D}{\gamma}\bigl(1-\e^{-2\gamma t}\bigr),
\end{gathered}
\end{equation}
with mean $m(t)$ and variance $v(t)$.
Eq.~\eqref{eq:green} is the limiting case $s_0\to0$.
This provides the exact reference solution for our numerical tests.
As $t\to\infty$, $m(t)\to0$ and $v(t)\to D/\gamma$, and every solution converges to the \emph{normalized stationary solution} \cite{Risken1989}
\begin{equation}\label{solu}
f_\infty(x)=\sqrt{\frac{\gamma}{2\pi D}}\,
\exp\Bigl(-\frac{\gamma x^2}{2D}\Bigr),
\end{equation}
which is also the $t\to\infty$ limit of Eq.~\eqref{eq:green} and satisfies $J\equiv0$.

\section{Transparent boundary conditions}\label{sec:TBC}

\subsection{Interior and exterior problems}
Let $\Omega_0=(a,b)$ be the computational interval and split
\begin{equation*}
\R=\underbrace{(-\infty,a]}_{\Omega_-}
\cup \underbrace{(a,b)}_{\Omega_0}
\cup \underbrace{[b,\infty)}_{\Omega_+}.
\end{equation*}
We assume that the initial data is supported in the interior, $\operatorname{supp}f_I\subset(a,b)$, so in particular $f_I(a)=f_I(b)=0$.
In practice it suffices that $f_I$ is negligibly small outside $(a,b)$ (otherwise Ref.~\cite{Ehrhardt2008} provides a strategy for non-compact initial data).
For the OU process we take $a<0<b$, but this is not required by the construction.
The whole-line problem is then equivalent to the interior problem coupled to two exterior problems with zero initial data.
On $\Omega_+$, for example,
\begin{align*}
&\partial_t f_+ = D\partial_x^2 f_+ +\gamma\partial_x(xf_+),\quad x>b,\ t>0,\\
&f_+(b,t)=\Phi(t),\quad f_+(x,0)=0,\\
&f_+(x,t)\to0 \text{ as } x\to\infty .
\end{align*}
The right DtN operator $\mathcal{T}_+:\Phi\mapsto\partial_x f_+(b,\cdot)$ maps the boundary values to the boundary derivative, and the left operator $\mathcal{T}_-$ is defined analogously.
The interior problem with the TBCs
\begin{equation}\label{eq:TBCabstract}
\partial_x f(a,t)=(\mathcal{T}_-f(a,\cdot))(t),\quad
\partial_x f(b,t)=(\mathcal{T}_+f(b,\cdot))(t)
\end{equation}
has the restriction of the whole-line solution as its solution.
Unlike for wave or Schr\"odinger equations, there are no outgoing waves here: the TBC encodes exactly how much probability leaves the interval and how much returns to it from the exterior under the confining drift.

\subsection{Laplace transform and gauge transformation}
Let $\hat{f}(x,s)=\int_0^\infty\e^{-st}f(x,t)\,\dd t$, $\operatorname{Re}s>0$.
Transforming Eq.~\eqref{eq:fpe1} gives
$s\hat{f}-f_I=D\hat{f}''+\gamma x\hat{f}'+\gamma\hat{f}$, i.e.
\begin{equation}
   D\,\frac{\partial^2\hat{f}}{\partial x^2}
   +\gamma x\,\frac{\partial\hat{f}}{\partial x}
   +(\gamma-s)\hat{f}=-f_I(x).
\end{equation}
Since $f_I$ vanishes in $\Omega_\pm$, the exterior problems satisfy the homogeneous equation
\begin{equation}\label{eq:ODEhom}
D\,\frac{\partial^2\hat{f}}{\partial x^2}
+ \gamma x\frac{\partial\hat{f}}{\partial x}
+ (\gamma-s)\hat{f}= 0,\qquad x\in\Omega_\pm .
\end{equation}
We remove the first-order term by the gauge transformation
\begin{equation}\label{eq:newvariable}
   \hat{f}(x,s)=\e^{\alpha(x)}\,\hat{g}(x,s),\qquad
   \alpha(x)=-\frac{\gamma x^2}{4D},
\end{equation}
where $\alpha$ is determined by $2D\alpha'+\gamma x=0$.
Substituting
$\hat{f}'=\e^{\alpha}(\hat{g}'+\alpha'\hat{g})$ and
$\hat{f}''=\e^{\alpha}\bigl[\hat{g}''+2\alpha'\hat{g}'+(\alpha''+\alpha'^2)\hat{g}\bigr]$
into \eqref{eq:ODEhom}, the coefficient of $\hat{g}$ becomes
$D(\alpha''+\alpha'^2)+\gamma x\alpha'+\gamma-s=\gamma/2-s-\gamma^2x^2/(4D)$, and hence
\begin{equation} \label{eq:fpe4}
  \frac{\partial^2\hat{g}}{\partial x^2}
  -A(s,x)\,\hat{g}=0,\qquad
  A(s,x)=\frac{\gamma^2x^2}{4D^2}+\frac{s-\gamma/2}{D}.
\end{equation}
The transformation \eqref{eq:newvariable} is the classical symmetrization of the Fokker-Planck operator, $f=\e^{-\gamma V/(2D)}g$, which maps the FPE to an imaginary-time Schr\"odinger equation with the effective potential $\gamma^2V'^2/(4D)-\gamma V''/2$ \cite[Sec.~5.4]{Risken1989}.
For the OU process this potential is harmonic, $\gamma^2x^2/(4D)-\gamma/2$.

\subsection{Exact TBC via parabolic cylinder functions}\label{sec:exactTBC}

With the scaled variable $z=x\sqrt{\gamma/D}$, Eq.~\eqref{eq:fpe4} becomes Weber's equation \cite[Ch.~12]{DLMF}
\begin{equation}\label{eq:weber}
    \frac{\dd^2\hat{g}}{\dd z^2}-\Bigl(\frac{z^2}{4}+\nu\Bigr)\hat{g}=0,\qquad
\nu=\frac{s}{\gamma}-\frac{1}{2} .
\end{equation}
Its solution that is recessive as $z\to+\infty$ is the parabolic cylinder function $U(\nu,z)=D_{-\nu-1/2}(z)$, with $U(\nu,z)\sim z^{-\nu-1/2}\e^{-z^2/4}$.
The second solution grows like $\e^{z^2/4}$ and is excluded by the decay of $f_+$.
Hence the exterior solutions are
\begin{equation}
\hat{f}_\pm(x,s)=c_\pm(s)\,\e^{-\gamma x^2/(4D)}\,U\Bigl(\frac{s}{\gamma}-\frac{1}{2},\,\pm x\sqrt{\gamma/D}\Bigr).
\end{equation}
Using the recurrence $U'(\nu,z) = \tfrac{z}{2} U(\nu,z)-U(\nu-1,z)$ \cite[Eq.~12.8.3]{DLMF}, the $x$-derivative of the Gaussian factor cancels and we obtain the exact DtN maps in the Laplace domain,
$\partial_x\hat{f}(b,s) = \Lambda_+(s)\hat{f}(b,s)$ and $\partial_x\hat{f}(a,s) = \Lambda_-(s)\hat{f}(a,s)$, with
\begin{equation}\label{eq:exactTBC}
    \Lambda_\pm(s) = \mp\sqrt{\frac{\gamma}{D}}\,
   \frac{U \bigl( \nu-1,\,z_\pm \bigr)}{U\bigl(\nu,\,z_\pm\bigr)},\qquad
\nu = \frac{s}{\gamma}-\frac{1}{2},
\end{equation}
$z_+=b\sqrt{\gamma/D}$ and $z_-=|a|\sqrt{\gamma/D}$,
where for $\Lambda_-$ we assumed $a<0$ (otherwise replace $|a|$ by $-a$ and use the analytic continuation of $U$).
As a check, for $s=0$ we have $U(-\tfrac{1}{2},z)=\e^{-z^2/4}$ and $U(-\tfrac{3}{2},z)=z\,\e^{-z^2/4}$, so that $\Lambda_\pm(0)=-\gamma x/D$ at $x=b$ and $x=a$, respectively, which is the logarithmic derivative of the stationary solution \eqref{solu}.
In terms of the flux \eqref{eq:flux} the TBC reads
\begin{equation}\label{eq:fluxTBC}
    \hat{J}(b,s) = K_+(s)\hat{f}(b,s),\quad 
     K_+(s) = \gamma b + D\Lambda_+(s),
\end{equation}
and analogously at $x=a$ with $K_-(s)=\gamma a+D\Lambda_-(s)$.
In the time domain, $\partial_x f(b,t)=\Lap^{-1}\{\Lambda_+\}\ast f(b,\cdot)$ is a convolution in time.
The TBC is local in space but nonlocal in time.
We do not need its kernel explicitly: in Sec.~\ref{sec:CQ} we discretize the convolution directly from the Laplace symbol $\Lambda_\pm(s)$.

\subsection{Approximate ABCs from operator factorization}\label{sec:ABC}
A popular alternative to solving the exterior problem is to factorize the differential operator into incoming and outgoing parts.
For \eqref{eq:fpe4}, however,
\begin{equation}
    \Bigl(\partial_x-\sqrt{A}\Bigr) \Bigl(\partial_x+\sqrt{A}\Bigr)
   = \partial_x^2-A + \bigl(\partial_x\sqrt{A}\bigr),
\end{equation}
and the commutator term $(\sqrt{A})'=\gamma^2x/(4D^2\sqrt{A})$ does not vanish, because $A$ depends on $x$.
The factorization is therefore not exact, and the resulting boundary conditions are approximations of the exact TBC.
They are best understood through the Riccati equation satisfied by $\lambda = \hat{g}'/\hat{g}$, namely $\lambda'+\lambda^2=A$.
Its solutions that are recessive at $\pm\infty$ have the asymptotic (WKB) expansions
\begin{equation}\label{eq:wkb}
   \lambda_\pm = \mp\sqrt{A}-\frac{\partial_xA}{4A} + \mathcal{O}\bigl(|A|^{-3/2}\bigr),
\end{equation}
valid for $|s|\to\infty$ or $|x|\to\infty$, where the branch of the square root is chosen with $\operatorname{Re}\sqrt{A}>0$.
Thus the decaying exterior solution corresponds to the factor $\partial_x+\sqrt{A}$ at $x=b$ and to $\partial_x-\sqrt{A}$ at $x=a$.
Truncating \eqref{eq:wkb} after the first and second terms and using $\Lambda = \alpha'+\lambda$ gives two absorbing boundary conditions, which we call ABC1 and ABC2.

For the time-domain form we write $A(s,x)=(s+\beta(x))/D$ with
\begin{equation}
   \beta(x) = \frac{\gamma^2x^2}{4D}-\frac{\gamma}{2},
\end{equation}
and use $\Lap^{-1}\{(s+\beta)^{-1/2}\}=\e^{-\beta t}/\sqrt{\pi t}$ \cite[Ch.~V, Formula~(21)]{Bateman}.
Since $\sqrt{s+\beta}=s/\sqrt{s+\beta}+\beta/\sqrt{s+\beta}$, and $f(b,0)=0$, we have
\begin{equation}\label{eq:shifted}
\begin{split}
   \Lap^{-1}\bigl\{ \sqrt{s+\beta}\,\hat{u} \bigr\}
&=\frac{\dd}{\dd t}\int_0^t\frac{\e^{-\beta(t-\tau)}}{\sqrt{\pi(t-\tau)}}u(\tau)\,\dd\tau\\
&\quad+\beta\int_0^t\frac{\e^{-\beta(t-\tau)}}{\sqrt{\pi(t-\tau)}}u(\tau)\,\dd\tau\\
&=\e^{-\beta t}\,\partial_t^{1/2}\bigl(\e^{\beta t}u\bigr)(t)
=:\bigl(\partial_t+\beta\bigr)^{1/2}u(t),
\end{split}
\end{equation}
where $\partial_t^{1/2}u=\frac{\dd}{\dd t}\int_0^t u(\tau)\,(\pi(t-\tau))^{-1/2}\dd\tau$ is the Riemann-Liouville half derivative.
Returning to $f$ via $g=\e^{\gamma x^2/(4D)}f$ and $\partial_xg=\e^{\gamma x^2/(4D)}(\partial_xf+\frac{\gamma x}{2D}f)$, the Gaussian factor cancels at the fixed boundary point, and ABC1 reads
\begin{equation}\label{eq:abc1}
\frac{\partial f}{\partial x}+\frac{\gamma x}{2D}f
\pm\frac{1}{\sqrt{D}}\bigl(\partial_t+\beta(x)\bigr)^{1/2}f=0,
\end{equation}
with the upper sign at $x=b$ and the lower sign at $x=a$.
The second-order condition ABC2 adds the term $-\partial_xA/(4A)$, which in the time domain is a convolution with an exponential kernel:
\begin{equation}\label{eq:abc2}
\begin{split}
&\frac{\partial f}{\partial x}+\frac{\gamma x}{2D}f
\pm\frac{1}{\sqrt{D}}\bigl(\partial_t+\beta(x)\bigr)^{1/2}f\\
&\qquad+\frac{\gamma^2x}{8D}\int_0^t\e^{-\beta(x)(t-\tau)}f(x,\tau)\,\dd\tau=0,
\end{split}
\end{equation}
again at $x\in\{a,b\}$.
Both conditions coincide with the asymptotics of the exact maps \eqref{eq:exactTBC} for large $|s|$, i.e., they are accurate for short times and fast transients, but they cannot represent the long-time return of probability from the exterior.
This is confirmed numerically in Sec.~\ref{sec:results}.
The long-time failure can be quantified at $s=0$, which governs the approach to equilibrium.
The exact map gives $\Lambda_+(0)=-\gamma b/D$, whereas an expansion for large $\gamma b^2/D$ gives
\begin{equation}\label{eq:s0}
\begin{split}
\Lambda_+^{\mathrm{ABC1}}(0)&=-\frac{\gamma b}{D}+\frac{1}{2b}+\mathcal{O}\Bigl(\frac{D}{\gamma b^3}\Bigr),\\
\Lambda_+^{\mathrm{ABC2}}(0)&=-\frac{\gamma b}{D}-\frac{3D}{4\gamma b^3}+\mathcal{O}\Bigl(\frac{D^2}{\gamma^2 b^5}\Bigr).
\end{split}
\end{equation}
Hence neither condition is satisfied by the stationary solution \eqref{solu}: ABC1 underestimates the long-time outflow of probability and ABC2 overestimates it, with an error that decays much faster for ABC2 as the boundary moves away from the origin.
Note also that $\beta(x)<0$ for $|x|<\sqrt{2D/\gamma}$, so that the kernels in \eqref{eq:abc1}--\eqref{eq:abc2} then grow exponentially; the artificial boundaries should be placed at $|x|>\sqrt{2D/\gamma}$.

\section{Numerical discretization}\label{sec:num}
\subsection{Chang-Cooper scheme}\label{sec:CC}
We use a cell-centered grid on $[a,b]$ with $M$ cells of width $h=(b-a)/M$, cell centers $x_j=a+(j+\frac{1}{2})h$, $j=0,\ldots,M-1$, faces $x_{j+1/2}=a+(j+1)h$ (so that $x_{-1/2}=a$ and $x_{M-1/2}=b$), and time levels $t_n=n\Delta t$.
Following Chang and Cooper \cite{ChangCooper1970} (see also Refs.~\cite{Larsen1985, Mohammadi2015, Mohammadi2015Diss}), the numerical flux at $x_{j+1/2}$ is
\begin{equation}\label{eq:CCflux}
     J_{j+1/2}=B_{j+1/2}\bigl[(1-\delta_j)f_{j+1}+\delta_jf_j\bigr]+D\frac{f_{j+1}-f_j}{h},
\end{equation}
with $B_{j+1/2}=\gamma V'(x_{j+1/2})$ and
\begin{equation}
\delta_j=\frac{1}{w_j}-\frac{1}{\e^{w_j}-1},\qquad
w_j=\frac{B_{j+1/2}\,h}{D},
\end{equation}
where $\delta_j=1/2$ for $w_j\to0$.
This choice makes the discrete flux vanish exactly on the discrete equilibrium, $f_{j+1}/f_j=\e^{-w_j}$.
Equivalently, \eqref{eq:CCflux} can be written in the Scharfetter-Gummel form \cite{ScharfetterGummel1969}
\begin{equation}\label{eq:pq}
\begin{gathered}
   J_{j+1/2} = p_j f_{j+1} - q_j f_j,\\
   p_j = \frac{D}{h}\,\mathcal{B}(-w_j),\quad
q_j = \frac{D}{h}\,\mathcal{B}(w_j),
\end{gathered}
\end{equation}
with the \emph{Bernoulli function} $\mathcal{B}(w)=w/(\e^w-1)>0$.
The fully implicit scheme reads
\begin{equation}\label{eq:CCscheme}
\frac{f_j^{n+1}-f_j^n}{\Delta t}
=\frac{J_{j+1/2}^{n+1}-J_{j-1/2}^{n+1}}{h},\qquad j=0,\ldots,M-1 .
\end{equation}
Since $p_j,q_j>0$, the matrix of the scheme with zero-flux boundaries is an M-matrix, which gives unconditional positivity and $\ell^1$-stability.
For other positivity-preserving schemes we refer to  Refs.~\cite{Hu2023, Liu2024, Pareschi2005, Qi2025, Chapwanya2014, Itkin2026}.
Summing \eqref{eq:CCscheme} over $j$ yields the discrete analogue of \eqref{eq:massbalance},
\begin{equation}\label{eq:discretemass}
    h\sum_{j=0}^{M-1}f_j^{n+1}-h\sum_{j=0}^{M-1}f_j^{n}
     =\Delta t\bigl(J_{M-1/2}^{n+1}-J_{-1/2}^{n+1}\bigr).
\end{equation}
The scheme is closed by prescribing the two boundary fluxes $J_{-1/2}^{n}$ and $J_{M-1/2}^{n}$, which is where the boundary conditions enter.
Writing the boundary conditions in flux form fits the conservative structure and avoids ghost points.

\subsection{Discretization of the continuous TBC and ABCs}\label{sec:CQ}
All conditions of Sec.~\ref{sec:TBC} have the form $\hat{J}(b,s)=K_+(s)\hat{f}(b,s)$ with $K_+(s)=\gamma b+D\Lambda_+(s)$, and $\Lambda_+$ given by \eqref{eq:exactTBC} (exact TBC), $\Lambda_+ = -\gamma b/(2D)-\sqrt{A}$ (ABC1) or $\Lambda_+ = -\gamma b/(2D)-\sqrt{A}-\partial_xA/(4A)$ (ABC2), and analogously at $x=a$.
We discretize the time convolution by \emph{convolution quadrature (CQ)} based on the backward Euler method \cite{Lubich1988}, which is consistent with \eqref{eq:CCscheme}:
\begin{equation}\label{eq:CQ}
   J^n_{M-1/2} = \sum_{k=0}^{n-1} \omega_k^+ \,f_b^{n-k},\qquad
    \sum_{k=0}^\infty \omega_k^+ \zeta^k=K_+\Bigl(\frac{1-\zeta}{\Delta t}\Bigr),
\end{equation}
where $f_b$ is the value at $x=b$ extrapolated from the two adjacent cells, and the current value $f_b^n$ is treated implicitly.
The weights $\omega_k^\pm$ are computed by a fast Fourier transform of the symbol $K_\pm$ along a circle $|\zeta|=\rho<1$ \cite{Lubich1988}.
For the exact TBC, the symbol $\Lambda_\pm(s)$ is evaluated numerically from the exterior problem \eqref{eq:fpe4}.

\subsection{Discrete transparent boundary conditions}\label{sec:DTBC}
The discretized continuous TBC is not exactly transparent for the discrete scheme: the mismatch between the continuous exterior problem and the discrete interior scheme causes small artificial reflections, and positivity of the scheme is no longer guaranteed.
Following Refs.~\cite{Ehrhardt2001, Zisowsky2006, Arnold2003} we therefore derive the TBC directly for the fully discrete scheme \eqref{eq:CCscheme} posed on the whole grid $j\in\mathbb{Z}$.

Let $\hat{f}_j(z) = \mathcal{Z}\{f_j^n\} = \sum_{n\ge0} f_j^n z^{-n}$, $|z|>1$ \cite{Jury, Doetsch}.
In the right exterior cells $j\ge M$ we have $f_j^0=0$, so the $\mathcal{Z}$-transform of \eqref{eq:CCscheme} is
\begin{equation}
   \sigma\hat{f}_j = \frac{\hat{J}_{j+1/2}-\hat{J}_{j-1/2}}{h},\qquad
\sigma(z) = \frac{1-z^{-1}}{\Delta t},
\end{equation}
which by \eqref{eq:pq} is the three-term recurrence
\begin{equation}\label{eq:recurrence}
   p_j\hat{f}_{j+1}-\bigl(q_j+p_{j-1}+h\sigma\bigr)\hat{f}_j+q_{j-1}\hat{f}_{j-1}=0,\qquad j\ge M .
\end{equation}
The exterior solution is the solution of \eqref{eq:recurrence} that decays as $j\to\infty$ (the minimal solution).
Its ratio $r_j=\hat{f}_{j+1}/\hat{f}_j$ satisfies
\begin{equation}\label{eq:ratio}
r_{j-1}=\frac{q_{j-1}}{q_j+p_{j-1}+h\sigma-p_j\,r_j},
\end{equation}
so that $r_{M-1}(z)$ is given by a continued fraction, which we evaluate by the backward recursion \eqref{eq:ratio} started a few hundred cells beyond the boundary.
For a confining drift the minimal solution decays faster than exponentially, so this truncation is exact to machine precision.
The boundary flux then satisfies $\hat{J}_{M-1/2} = p_{M-1} \hat{f}_M-q_{M-1}\hat{f}_{M-1} = S_+(z) \hat{f}_{M-1}$ with
\begin{equation}\label{eq:Splus}
S_+(z)=p_{M-1}\,r_{M-1}(z)-q_{M-1}.
\end{equation}
Analogously, for the left exterior cells $j\le-1$, the ratio $l_j = \hat{f}_{j-1}/\hat{f}_j$ satisfies $l_{j+1} = p_j/(q_j+p_{j-1} + h\sigma-q_{j-1}l_j)$, and $\hat{J}_{-1/2} = S_-(z)\hat{f}_0$ with $S_-(z)=p_{-1}-q_{-1}\,l_0(z)$.
Transforming back gives the \emph{discrete TBC}
\begin{equation}\label{eq:DTBC}
J_{M-1/2}^n = \sum_{k=0}^{n-1} s_k^+ f_{M-1}^{n-k},\qquad
J_{-1/2}^n=\sum_{k=0}^{n-1} s_k^{-} f_0^{n-k},
\end{equation}
where $s_k^\pm$ are the coefficients of $S_\pm$ in powers of $z^{-1}$.
The initial values at the boundary cells do not enter the convolution, since the exterior cells are coupled to the interior only at the new time level.
Since $S_\pm$ depends on $z$ only through $\sigma$, the coefficients $s_k^\pm$ are computed by the same FFT procedure as the CQ weights.

The discrete TBC has the following properties.
\begin{enumerate}
\item By construction, the solution of \eqref{eq:CCscheme}, \eqref{eq:DTBC} on $[a,b]$ coincides with the restriction of the solution of the scheme on the whole grid. 
Consequently it inherits the properties of the whole-line Chang-Cooper scheme, in particular positivity and unconditional stability, and no artificial reflections occur.
\item The derivation uses only the exterior coefficients $p_j,q_j$. 
It therefore applies to any drift $V'$ in the exterior, including potentials for which no closed-form continuous TBC is available, and it requires no special functions.
\item The discrete mass balance \eqref{eq:discretemass} holds exactly with the boundary fluxes \eqref{eq:DTBC}.
\item The cost of the convolution is $\mathcal{O}(n)$ operations per time step and boundary. For long simulations it can be reduced by approximating $s_k^\pm$ by a sum of exponentials \cite{Arnold2003}.
\end{enumerate}

\section{Numerical results}\label{sec:results}
\subsection{Ornstein-Uhlenbeck process}
We take $\gamma=D=1$, the interval $[a,b]=[-2,2]$, and a Gaussian initial density with mean $x_0=0.5$ and standard deviation $s_0=0.15$, which is smaller than $10^{-21}$ outside $[a,b]$.
Since the stationary solution \eqref{solu} has unit standard deviation, about 4.6\,\% of the probability lies outside $[a,b]$ at equilibrium, so the boundaries are tested severely.
We use $M=400$ cells ($h=0.01$), $\Delta t=2\times10^{-3}$ and $T=4$, and compare five boundary closures: zero flux, ABC1 \eqref{eq:abc1}, ABC2 \eqref{eq:abc2}, the exact TBC \eqref{eq:exactTBC} discretized by CQ, and the discrete TBC \eqref{eq:DTBC}.
The error is measured in the relative maximum norm against the exact solution \eqref{eq:gauss}.

\begin{figure}[tbp]
\centering
\includegraphics[width=\columnwidth]{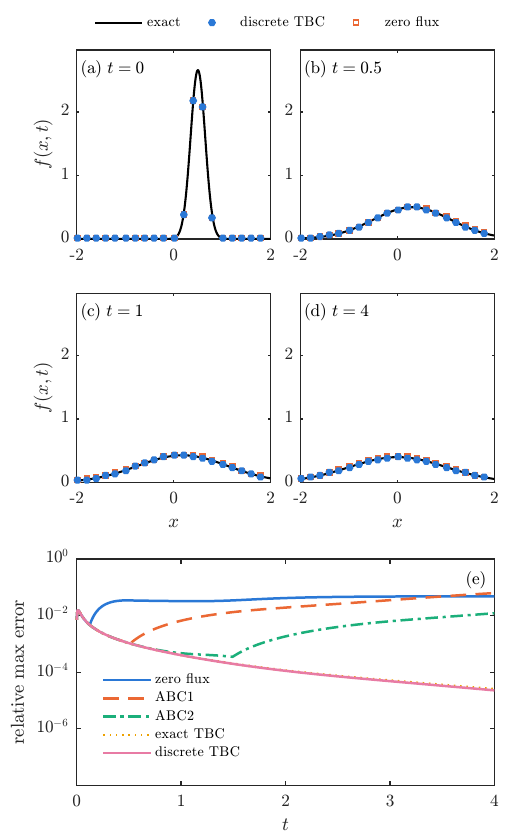}
\caption{OU process on $[-2,2]$ with $\gamma=D=1$.
(a)--(d) Exact solution (lines) and numerical solutions with the discrete TBC (circles) and zero-flux boundaries (squares) at $t=0$, $0.5$, $1$ and $4$.
(e) Relative maximum error versus time for the five boundary closures; the curves for the exact TBC and the discrete TBC overlap.}
\label{fig:ou}
\end{figure}

\begin{table}[tbp]
\caption{Relative maximum error for the OU test of Fig.~\ref{fig:ou} ($h=0.01$, $\Delta t=2\times10^{-3}$).}
\label{tab:ou}
\begin{ruledtabular}
\begin{tabular}{lccc}
Boundary condition & $t=1$ & $t=2$ & $t=4$\\
\hline
Zero flux & $3.2\times10^{-2}$ & $4.2\times10^{-2}$ & $4.8\times10^{-2}$\\
ABC1, Eq.~\eqref{eq:abc1} & $6.6\times10^{-3}$ & $1.9\times10^{-2}$ & $6.2\times10^{-2}$\\
ABC2, Eq.~\eqref{eq:abc2} & $4.7\times10^{-4}$ & $1.8\times10^{-3}$ & $1.2\times10^{-2}$\\
Exact TBC, Eq.~\eqref{eq:exactTBC} & $4.0\times10^{-4}$ & $1.1\times10^{-4}$ & $2.5\times10^{-5}$\\
Discrete TBC, Eq.~\eqref{eq:DTBC} & $4.0\times10^{-4}$ & $1.1\times10^{-4}$ & $2.3\times10^{-5}$
\end{tabular}
\end{ruledtabular}
\end{table}

Figure~\ref{fig:ou} and Table~\ref{tab:ou} summarize the results.
With zero-flux boundaries the error saturates at about 5\,\%, because the probability that should leave the interval is reflected.
ABC1 and ABC2 are accurate initially, ABC2 even at the level of the discretization error up to $t\approx1.5$, but their errors grow once the density has interacted with the boundaries for some time; at $t=4$ ABC1 is even worse than the reflecting wall.
The discretized exact TBC and the discrete TBC give errors that decrease with time to about $2\times10^{-5}$ at $t=4$, which is the discretization error of the interior scheme.
Moreover, the discrete TBC reproduces the solution of the same scheme on the large interval $[-12,12]$ up to round-off, confirming its exact transparency, and all computed densities remained positive.

\begin{figure}[tbp]
\centering
\includegraphics[width=\columnwidth]{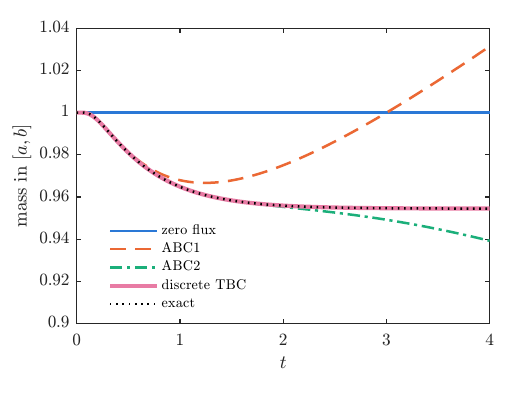}
\caption{Mass in $[a,b]$ versus time for the OU test of Fig.~\ref{fig:ou}; the exact curve is computed from Eq.~\eqref{eq:gauss}.}
\label{fig:mass}
\end{figure}

Figure~\ref{fig:mass} shows the mass in $[a,b]$.
The zero-flux condition conserves it artificially, while the discrete TBC follows the exact curve (maximum deviation $5.2\times10^{-5}$) as it relaxes to the equilibrium value $0.9545$.
ABC1 underestimates the outflow, and the mass in $[a,b]$ even exceeds one ($1.03$ at $t=4$), whereas ABC2 overestimates it, in agreement with Eq.~\eqref{eq:s0}.
Longer runs show that these are persistent drifts rather than transients (at $t=40$ the mass in $[-2,2]$ is $3.56$ for ABC1 and $0.43$ for ABC2 instead of $0.954$).
They become smaller when the boundaries are moved further out.

\begin{table*}[tbp]
\caption{Relative maximum error at $T=2$ for the OU test under refinement with $\Delta t=h$.}
\label{tab:conv}
\begin{ruledtabular}
\begin{tabular}{lccccc}
$h=\Delta t$ & zero flux & ABC1 & ABC2 & exact TBC & discrete TBC\\
\hline
$0.04$ & $4.2\times10^{-2}$ & $2.0\times10^{-2}$ & $2.1\times10^{-3}$ & $2.3\times10^{-3}$ & $2.3\times10^{-3}$\\
$0.02$ & $4.2\times10^{-2}$ & $1.9\times10^{-2}$ & $1.8\times10^{-3}$ & $1.1\times10^{-3}$ & $1.1\times10^{-3}$\\
$0.01$ & $4.2\times10^{-2}$ & $1.9\times10^{-2}$ & $1.8\times10^{-3}$ & $5.6\times10^{-4}$ & $5.5\times10^{-4}$\\
$0.005$ & $4.2\times10^{-2}$ & $1.9\times10^{-2}$ & $1.8\times10^{-3}$ & $2.8\times10^{-4}$ & $2.8\times10^{-4}$
\end{tabular}
\end{ruledtabular}
\end{table*}

Under refinement with $\Delta t=h$ (Table~\ref{tab:conv}) the exact TBC and the discrete TBC converge with first order, as expected for the backward Euler method, while the errors of the zero-flux condition, ABC1 and ABC2 stagnate at $4.2\times10^{-2}$, $1.9\times10^{-2}$ and $1.8\times10^{-3}$.
These are modelling errors of the boundary conditions, which no refinement can remove.
The discretized exact TBC and the discrete TBC give nearly identical errors, but the discrete TBC is simpler and cheaper to set up, since it needs no special functions.

\subsection{Double-well potential}
To illustrate that the discrete TBC is not restricted to the OU process, we consider the double-well potential $V(x)=x^4/4-x^2/2$ with $\gamma=1$, $D=0.2$, on $[a,b]=[-1.5,1.5]$.
The initial density is a Gaussian with mean $0.9$ and standard deviation $0.1$, truncated to $[a,b]$, and we use $h=0.01$, $\Delta t=5\times10^{-3}$ and $T=10$.
No closed-form continuous TBC is available here, but the discrete TBC only requires the exterior coefficients $p_j,q_j$.
As reference we solve the same scheme on $[-5,5]$ with zero-flux boundaries, which is indistinguishable from the whole-line discrete solution because the drift is strongly confining.

\begin{figure}[tbp]
\centering
\includegraphics[width=\columnwidth]{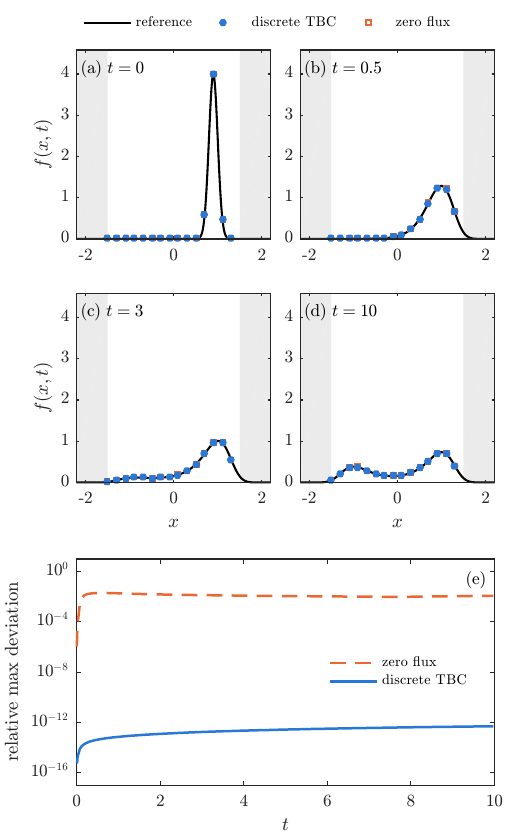}
\caption{Double-well potential $V=x^4/4-x^2/2$, $\gamma=1$, $D=0.2$, computational interval $[-1.5,1.5]$ (white).
(a)--(d) Reference solution on $[-5,5]$ (lines), discrete TBC (circles) and zero-flux boundaries (squares) at $t=0$, $0.5$, $3$ and $10$.
(e) Relative maximum deviation from the reference on $[-1.5,1.5]$.}
\label{fig:dw}
\end{figure}

The discrete TBC agrees with the reference up to round-off over the whole time interval (Fig.~\ref{fig:dw}e), whereas zero-flux boundaries give deviations of up to $2.0\times10^{-2}$, because the probability that should spread beyond $\pm1.5$ is reflected.
At $t=10$ the reference solution has mass $0.9865$ in $[a,b]$, which the discrete TBC reproduces to all digits shown, while the zero-flux condition keeps it at one.
The density remained positive throughout.

\section*{Conclusions and outlook}
We derived transparent boundary conditions for the Fokker-Planck equation on the real line.
For the Ornstein-Uhlenbeck process the exact DtN maps are ratios of parabolic cylinder functions, Eq.~\eqref{eq:exactTBC}.
The operator factorization approach does not give an exact TBC for this variable-coefficient problem.
It yields the asymptotic conditions ABC1 and ABC2, Eqs.~\eqref{eq:abc1}--\eqref{eq:abc2}, which are accurate for short times but fail to capture the return of probability from the exterior at later times.
For the discretized problem, the discrete TBC derived from the $\mathcal{Z}$-transform of the Chang-Cooper scheme is exact up to round-off, preserves positivity and mass balance, requires no special functions and applies to general confining drifts.

Natural extensions include space- and time-dependent diffusion coefficients, fast sum-of-exponentials approximations of the convolution coefficients \cite{Arnold2003}, second-order time discretizations (e.g., BDF2-based discrete TBCs), higher-dimensional and kinetic Fokker-Planck equations, and Fokker-Planck equations on metric graphs, where TBCs at the outer vertices of infinite edges would allow the simulation of transport on networks with semi-infinite leads.

\section*{Acknowledgements}
JM thanks the German Academic Exchange Service (DAAD) for providing a scholarship under the programme ``Research Grants in Germany, 2026'' (Programme ID No. 57812126), which supported his short-term research stay at the University of Wuppertal.


\end{document}